\documentclass[a4paper]{article}
\usepackage{amsfonts}
\usepackage{amsmath}
\usepackage{amssymb}
\usepackage{amsthm}
\usepackage{graphicx} 
\usepackage{nicematrix}
\usepackage{tikz}
\usepackage{enumitem}
\usepackage{url}
\usepackage{enumitem}
\usepackage{hyperref}
\usetikzlibrary{cd}

\title{Hadamard Products of Ask Zeta Functions}

\usepackage{amsthm}

\theoremstyle{plain}
\newtheorem{theorem}{Theorem}[section]
\newtheorem{proposition}[theorem]{Proposition}
\newtheorem{corollary}[theorem]{Corollary}
\newtheorem{lemma}[theorem]{Lemma}
\newtheorem{conjecture}[theorem]{Conjecture}

\theoremstyle{definition}
\newtheorem{definition}[theorem]{Definition}
\newtheorem{remark}[theorem]{Remark}

\newtheorem{question}{Question}

\DeclareMathOperator{\Hom}{Hom}
\DeclareMathOperator{\Ker}{Ker}
\DeclareMathOperator{\ask}{ask}

\DeclareMathOperator{\Tr}{Tr}

\DeclareMathOperator{\BH}{BH}

\DeclareMathOperator{\M}{M}

\DeclareMathOperator{\Des}{Des}
\DeclareMathOperator{\des}{des}
\DeclareMathOperator{\cone}{cone}

\DeclareMathOperator{\Neg}{Neg}
\DeclareMathOperator{\nega}{neg}

\newcommand{\R}{\mathbb{R}}
\newcommand{\Q}{\mathbb{Q}}
\newcommand{\Z}{\mathbb{Z}}
\newcommand{\N}{\mathbb{N}}

\author{Mario Falciatore}
\date{}

\begin{document}

\maketitle

\begin{abstract}
    We prove a generalisation of a multivariate generating function identity of Beck and Braun for signed permutations. We apply this identity to obtain explicit combinatorial formulae for Hadamard products of rational generating functions, with applications to ask zeta functions of direct sums of modules of matrices. In particular, we give a complete answer to an open problem of Rossmann and Voll on direct sums of modules of matrices. We also investigate the behaviour of ask zeta functions under operations on hypergraphs with a focus on their maximal poles. 
\end{abstract}
\section{Introduction}
\textbf{Permutation statistics.} \quad Permutation statistics, such as descent numbers and major indices, play a central role in algebraic and enumerative combinatorics. Their study has led to numerous generating-function identities. A classical example is Carlitz's identity \cite{Carlitz}, which studies the joint distribution of descent numbers and major indices of the symmetric group.

These identities admit natural generalisations to other groups, including the groups of signed permutations \cite[Theorem 3.7]{Gessel}, \cite[Equation (26)]{Gessel}. In their work on Euler–Mahonian statistics, Beck and Braun \cite{coning} developed a geometric approach to such identities using polyhedral geometry. In particular, \cite[Theorem 6.9]{coning} provides a multivariate identity involving descent statistics on the group of signed permutations. 

\paragraph{Ask zeta functions and hypergraphs.} Introduced by Rossmann in \cite{Tob2018}, ask zeta functions are generating functions encoding the average sizes of kernels of matrices over quotients of compact discrete valuation rings. These functions arise in the enumeration of orbits and conjugacy classes of suitable linear groups.

A particularly interesting family of ask zeta functions is obtained from hypergraphs. In \cite{Cico},  Rossmann and Voll  define a module of matrices whose support is constrained by the incidence structure of the hypergraph. They also establish strong uniformity results for the associated ask zeta functions and provid explicit rational expressions in terms of the combinatorics of the underlying hypergraph.

Given two formal power series $A(T)=\sum_{k=0}^\infty a_k T^k$ and $B(T)=\sum_{k=0}^\infty b_k T^k$ over a field $K$, their Hadamard product is the formal power series defined by
\begin{equation*}
    A(T) *_T B(T) = \sum_{k=0}^\infty a_kb_k T^k.
\end{equation*}
A formal power series $A(T)=\sum_{k=0}^\infty a_k T^k$ is rational if there exist two polynomials $P(T)$,$Q(T) \in K[T]$ such that $A(T)=\frac{P(T)}{Q(T)}$. 

One of the properties of ask zeta functions we are interested in is that the ask zeta function of direct sum of modules is the Hadamard product of the ask zeta functions of the modules. Here, given two modules of matrices $M\subseteq \M_{d,e}(R)$ and $M'\subseteq \M_{d',e'}(R)$ over a commutative ring $R$, we consider their direct sum $M\oplus M'$ as a diagonally embedded submodule of $\M_{d+d',e+e'}(R)$. Although Hadamard products of rational generating functions are again rational \cite[Chapter~1]{hadoverK}, finding explicit combinatorial expressions for them can be considerably more difficult.

In \cite[Question 10.4(b)]{Cico}, Rossmann and Voll asked if there is an interpretation of the ask zeta function associated with direct sums of full matrix modules in terms of statistics on Weyl groups or, more generally, reflection groups (see Question \ref{Q10b} in Section \ref{sec4}). 

A partial answer was provided by Carnevale, Moustakas and Rossmann in \cite[Corollary 5.11]{Colour}, assuming that the differences between the row and column dimensions of the matrix modules are constant. The problem remained open in its general form. 

\paragraph{Main result: a multivariate identity for signed permutations.} The central tool of the present paper is Theorem \ref{hadamard},  a generalisation of \cite[Theorem 6.9]{coning} of Beck and Braun. We extend this identity by allowing an independent parameter for each coordinate.
More precisely, our identity provides a combinatorial description of the generating function

$$
\sum_{k=0}^\infty \prod_{j=1}^n \big([k+1]_{z_j}+w_jz_{-j}^{-1}[k]_{z^{-1}_{-j}}\big)T^k 
$$
in terms of statistics on the group of signed permutations. Here, for a positive integer $m$ and a real number $x$, we write, as usual, $[m]_x = \frac{1-x^m}{1-x}= 1 + x + \dots +x^{m-1}$ with the conventions $[0]_x=0$ and $[m]_1=m$.

Our proof follows the geometric approach of Beck and Braun with a modification that consists in assigning independent weights $w_j$. We can recover the original result by specialising all these weights to a common value.

\paragraph{Applications to Hadamard products.} Our main application concerns ask zeta functions of direct sums of modules whose associated rational functions are of the form 
\begin{equation*}
    \frac{1-X^cT}
{(1-X^aT)(1-X^bT)}.
\end{equation*}

Theorem \ref{hadamard of generic matrices} provides an explicit combinatorial expression for their Hadamard products in terms of signed permutations. In particular, we remove the restriction appearing in \cite[Corollary 5.11]{Colour} and provide a full answer to Question \ref{Q10b}. In this way, the multivariate identity of Theorem \ref{hadamard} provides a direct connection between the combinatorics of signed permutations and the explicit computation of ask zeta functions.

\paragraph{Further results.} We also study how ask zeta functions behave under operations on hypergraphs. In particular, we consider disjoint unions with block hypergraphs. We obtain explicit formulae describing the effects of these operations in terms of substitutions and differential operators acting on rational generating functions.

We further investigate the poles of ask zeta functions of hypergraphs. We determine the maximal real pole and show that it behaves additively under disjoint unions.

\paragraph{The outline of the paper is as follows.}
In Section \ref{sec2} we collect the basics about ask zeta functions and hypergraphs with a focus on their relation. In Section \ref{sec3} we collect some preliminaries on signed permutations and the polyhedral geometry needed to state and prove the generalisation of \cite[Theorem 6.9]{coning}. In Section \ref{sec4} we study the behaviour of ask zeta functions of modules under the operation of union with a full module of matrices showing a connection between the square case and Stirling numbers of the second kind and Eulerian polynomials. In Section \ref{sec5} we study the applications of our central tool on ask zeta functions with a focus on ask zeta functions of hypergraphs and their maximal poles. In Section \ref{sec6} we establish some results on ask zeta functions of hypergraphs due to the previous sections.

\section{Preliminaries} \label{sec2}
\subsection{Ask zeta functions}
For a commutative ring $R$, we will denote by $\M_{d,e}(R)$ the $R$-module of $d \times e$ matrices over $R$. A \textbf{module representation} over $R$ is a linear map $\theta \colon M \to \Hom(N,O)$, where $M,N$ and $O$ are $R$-modules. We identify $\M_{d,e}(R)$ with $\Hom(R^d,R^e)$
via right multiplication. In particular, any module of
matrices $M\subseteq \M_{d,e}(R)$ gives rise to a module
representation $M\hookrightarrow \Hom(R^d,R^e)$. \\

Let $\mathfrak{O}$ be a compact discrete valuation ring and let $\mathfrak{P}$ be its maximal ideal. Two examples of such rings are the $p$-adic integers $\mathbb{Z}_p$ and the formal power series $\mathbb{F}_q[[T]]$ with coefficients in the finite field $\mathbb{F}_q$. We will write $\mathfrak{P}^n= \mathfrak{P}\cdots\mathfrak{P}$ for the $n$-th ideal power of $\mathfrak{P}$ and $\mathfrak{O}_n=\mathfrak{O/P^n}$.

 For a finitely generated $\mathfrak{O}$-module $M$ and for an $\mathfrak{O}$-module representation
    \begin{equation*}
        \theta \colon M \to \M_{d,e}(\mathfrak{O}),
    \end{equation*} we denote by 
    \begin{equation*}
        \theta ^{\mathfrak{O}_n} \colon M \otimes \mathfrak{O}_n \to \M_{d,e}(\mathfrak{O}_n)
    \end{equation*}
the map induced by $\mathfrak{O}_n$. 
The \underline{a}verage \underline{s}ize of the \underline{k}ernel associated with $\theta^{\mathfrak{O}_n}$ is the rational number
    \begin{equation*}
       \ask(\theta^{\mathfrak{O}_n}) = \frac{1}{|M \otimes\mathfrak{O}_n|}\sum_{a \in M\otimes \mathfrak{O}_n} |\Ker(a\theta^{\mathfrak{O}_n})|.
   \end{equation*}
 
\begin{definition}[{\cite[\S1]{Tob2018}}]

   Let $M$ be a finitely generated $\mathfrak{O}$-module and let $\theta \colon  M \to \M_{d,e}(\mathfrak{O})$ be an $\mathfrak{O}$-module representation. The \textbf{ask zeta function} of $\theta$ is
   \begin{equation*}
       Z_\theta^{\ask} := \sum_{n=0}^\infty \ask(\theta^{\mathfrak{O}_n})T^n \in \mathbb{Q}[[T]].
   \end{equation*}
   \end{definition}
When $M$ is a submodule of $\M_{d,e}(\mathfrak{O})$ for some non-negative integers $d$ and $e$, we will often write $Z_M^{\ask}$ for the ask zeta function of the inclusion $\iota: M \hookrightarrow \M_{d,e}(\mathfrak{O})$. \\
It turns out that zeta functions of the form $Z_{\theta}^{\ask}$ encode numbers of orbits and conjugacy classes of suitable linear groups, see \cite[Theorem 1.7]{Tob2018}.
\subsection{Hypergraphs}
A hypergraph $H = (V, E, |\cdot|)$ on $n$ vertices and $m$ hyperedges consists of a set of \textbf{vertices} $V=\{v_1,...,v_n\}$, a set of symbols $E = \{e_1,...,e_m\}$ called \textbf{hyperedges} and for each $1\leq j \leq m$, a \textbf{support set} $|e_j|$ which is a subset of $V$. \\

Given a hypergraph $H=(V,E,|\cdot|)$, let $\M(H) \subset \M_{n,m}(\mathbb{Z})$ be the module of all matrices $[a_{ij}]$ with
$a_{ij} = 0$ whenever $v_i \not \in|e_j|$. Define the \textbf{incidence representation} of $H$ to be the inclusion
\begin{equation*}
    \eta: \M(H) \hookrightarrow \M_{n,m}(\mathbb{Z}).
\end{equation*}
For any compact discrete valuation ring $\mathfrak{O}$, $\eta$ induces the map
\begin{equation*}
    \eta ^\mathfrak{O} : \M(H) \otimes \mathfrak{O} \to \M_{n,m} (\mathfrak{O}).
\end{equation*}
This allows us to attach the ask zeta function $Z^{\ask}_{\eta^\mathfrak{O}}(T)$ to the hypergraph $H$. Although $\eta$ and $\eta ^\mathfrak{O}$ depend on the order of vertices and hyperedges, this is not the case for $Z^{\ask}_{\eta^\mathfrak{O}}(T)$, see \cite[\S 3.2]{Cico}.\\

The following two theorems show that these zeta functions admit a uniform rational expression depending only on the combinatorics of $H$. 
\begin{theorem} [{\cite[Theorem A(i)]{Cico}}]
   Let $H$ be a hypergraph with incidence representation $\eta$. Then, there exists $W_{H}(X,T) \in \mathbb{Q}(X,T)$ such that, for each compact discrete valuation ring $\mathfrak{O}$, 
    \begin{equation*}
        Z^{\ask}_{\eta^\mathfrak{O}}(T) = W _H (q,T),
    \end{equation*}
    where $q$ denotes the residue field size of $\mathfrak{O}$. 
\end{theorem}
\begin{theorem}[{\cite[Theorem C]{Cico}}, cf. {\cite[Theorem 1.14]{Cico2}}] \label{thmC}
    Let $H=(V,E,|\cdot|)$ be a hypergraph. Let us denote by $\widehat{\mathrm{WO}}(V)$ the poset of flags of subsets of $V$. Then
\begin{equation} \label{weak order equation}
    W _{H} (X, T) =
\sum_{y \in \widehat{\mathrm{WO}}(V)}
(1 - X^{-1})^{|\sup(y)|}
\prod_{U \in y}
\frac{X^{|U| - |\check{U}|}T
}{
1 - X^{|U| - |\check{U}|}T
}.
\end{equation}
where $\check{U}= \{e \in E: U \cap|e|\neq \varnothing \}$ for $U \subset V$. 
\end{theorem}
Moreover, these theorems give us an explicit map $H \mapsto W_H(X,T)$ from hypergraphs to rational functions in $\mathbb{Q}(X,T)$.
\begin{theorem} [{\cite[Corollary 1.4]{Cico}}] \label{Functional equation}
    Let $H$ be a hypergraph on $n$ vertices. Then 
    \begin{equation*}
        W_H(X^{-1},T^{-1})=-X^nT \, W_H(X,T).
    \end{equation*}
\end{theorem}
\section{Signed permutations and polyhedral geometry} \label{sec3}
The aim of this section is to establish a generalisation of \cite[Theorem 6.9]{coning} using the combinatorics of signed permutations and polyhedral geometry. This result will be our main tool for computing Hadamard products of ask zeta functions in \S \ref{section poles and had}. \\

For a positive integer $n$, we write $[\pm n]=\{-n,\ldots,-1,1,\ldots,n\}$ and $[n]=\{1,\ldots,n\}$. The group of \textbf{signed permutations} $B_n$ is the group of all bijections $\pi^\varepsilon\colon [\pm n]\to[\pm n]$ satisfying $\pi^\varepsilon(-i)=-\pi^\varepsilon(i)$ for all $i\in[n]$. For each $i\in[n]$, we write $\pi^\varepsilon(i)=\varepsilon_i\pi_i$, where $\pi_i=|\pi^\varepsilon(i)|$ and $\varepsilon_i\in\{-1,1\}$. Thus, each $\pi^\varepsilon\in B_n$ can be uniquely represented as
\[
    \pi^\varepsilon
    =(\varepsilon_1\pi_1,\ldots,\varepsilon_n\pi_n)
    =\pi_1^{\varepsilon_1}\cdots\pi_n^{\varepsilon_n},
\]
where $\pi=(\pi_1,\ldots,\pi_n)\in S_n$ and
$\varepsilon=(\varepsilon_1,\ldots,\varepsilon_n)
\in\{-1,1\}^n$.
We will write both $\varepsilon_i\pi_i$ and $\pi_i^{\varepsilon_i}$ depending on which one is more convenient. \\

The \textbf{descent set} of a signed permutation $\pi^\varepsilon \in B_n$ is 
$$
\Des(\pi^\varepsilon)
=
\begin{cases}
\{
i\in[n-1] :
\pi^{\varepsilon_i}
>
\pi_{i+1}^{\varepsilon_{i+1}}\},
& \text{if } \varepsilon_1=1,\\[2mm]
\{
i\in[n-1] :
\pi_i^{\varepsilon_i}
>
\pi_{i+1}^{\varepsilon_{i+1}}
\}
\cup \{0\},
& \text{otherwise}.
\end{cases}
$$
We will denote by $\des(\pi^\varepsilon)$ the size of $\Des(\pi^\varepsilon)$. In particular, this definition of descent set is compatible with the \textbf{natural order} on $[\pm n]$: 
\begin{equation}
    -n<-n+1<\dots<-1<1<2<\dots<n.
\end{equation}
The \textbf{negative set} of a signed permutation $\pi^\varepsilon \in B_n$ is
\begin{equation*}
    \Neg(\pi^\varepsilon) :=\{i \in [n]: \varepsilon_i=-1\}.
\end{equation*}
We will denote by $\nega(\pi^\varepsilon)$ the size of $\Neg(\pi^\varepsilon)$. 

Let $I_n = \{\rho^\gamma\in B_n: \Des(\rho^\gamma)\subseteq\{0\}\}$. In other words, $I_n$ consists of all signed permutations whose entries are increasing with respect to the natural order.
For a permutation $\rho^\gamma\in I_n$, following \cite[\S 5]{coning}, define 
\begin{equation*}
    \Box_{\rho^\gamma}=\left\{x \in \R^n:\begin{array}{ll}
0\leq x_{\rho_j}\leq 1
    & \text{if } j\geq \operatorname{neg}(\rho^\gamma)+1,\\[2mm]
0<-x_{\rho_j}\leq 1
    & \text{if } j\leq \operatorname{neg}(\rho^\gamma)
\end{array}\right\}
\end{equation*}

For $(\rho^\gamma,\tau)\in I_n \times S_n$, define
\begin{equation*}
    \pi^\varepsilon=\rho^\gamma\tau
\end{equation*}

and
\begin{equation*}
    \Delta_{\pi^\varepsilon}
:=
\left\{
x\in\Box_{\rho^\gamma} :
\begin{array}{l}
0\leq \varepsilon_1x_{\pi_1}
\leq \cdots
\leq \varepsilon_nx_{\pi_n}
\leq 1,\\[2mm]
\varepsilon_jx_{\pi_j}
<
\varepsilon_{j+1}x_{\pi_{j+1}}
\quad
\text{if } j\in\Des(\pi^\varepsilon)
\end{array}
\right\},
\end{equation*}

where $\varepsilon_0x_{\pi_0}:=0$.
\begin{lemma}[{cf. \cite[Theorem 6.9]{coning}}] \label{decomposition}
With the notation above, the following
\begin{equation*}
    [-1,1]^n
=
\bigcup_{\rho^\gamma\in I_n}
\Box_{\rho^\gamma},
\end{equation*}

\begin{equation*}
    \Box_{\rho^\gamma}
=
\bigcup_{\substack{
\pi^\varepsilon=\rho^\gamma \tau\\
\tau\in S_n
}}
\Delta_{\pi^\varepsilon},
\end{equation*}
are disjoint unions.
\end{lemma}
\begin{definition}
    For a non-empty subset $C$ of $\R^n$, the \textbf{cone} over $C$, denoted by $\cone(C)$, is the non-negative span of $\{(1,x) \in \R^{n+1}:x \in C \}$.
\end{definition}
\begin{definition} \label{genertingfunction}
    For a positive integer $n$, a non-empty subset $C$ of $\mathbb{R}^{n+1}$ and a vector $\boldsymbol{w}=(w_1,\dots,w_n)$ in $\Q^n$, we define the \textbf{generating function} of $C$ on $2n+1$ variables as 
    \begin{equation*}
        \sigma_C(\boldsymbol{w};z_{\pm 1},z_{\pm 2},\dots,z_{\pm n},T) = \sum_{m \in C \cap \Z^{n+1}} T^{m_0} \prod_{i:m_i\geq 0 } z_i^{m_i} \prod_{i:m_i<0} w_i z_{-i}^{m_i}.
    \end{equation*} 
\end{definition}
For a signed permutation $\pi^\varepsilon$ in $B_n$ and a vector $\boldsymbol{w}=(w_1,\dots,w_n)$ in $\mathbb{Q}^n$, let 
\begin{equation*} 
    \alpha(\pi^\varepsilon,\boldsymbol{w}) = \prod_{\substack{i \in [n] \\ \varepsilon_i=-1}}  w_{\pi_i}.
\end{equation*}
We can now state the main theorem of this section.
\begin{theorem} \label{hadamard}
Let $n$ be a positive integer and let $\boldsymbol{w} \in \mathbb{Q}^n$. Then 
\begin{equation*}
    \sum_{k=0}^\infty \prod_{j=1}^n \big([k+1]_{z_j}+w_jz_{-j}^{-1}[k]_{z^{-1}_{-j}}\big)T^k = \sum_{\pi^\varepsilon\in B_n} \alpha(\pi^\varepsilon,\boldsymbol{w})\frac{\prod_{j \in \Des(\pi^\varepsilon)}z_{\varepsilon_{j+1}\pi_{j+1}}^{\varepsilon_{j+1}}z_{\varepsilon_{j+2}\pi_{j+2}}^{\varepsilon_{j+2}}\dots z_{\varepsilon_n\pi_n}^{\varepsilon_{n}}T}{\prod_{j=0}^n (1-z_{\varepsilon_{j+1}\pi_{j+1}}^{\varepsilon_{j+1}}z_{\varepsilon_{j+2}\pi_{j+2}}^{\varepsilon_{j+2}}\dots z_{\varepsilon_n\pi_n}^{\varepsilon_{n}}T)} 
\end{equation*}
\begin{proof}
The left-hand side of the identity coincides with the generating function of the cone over the cube $[-1,1]^n$ associated with the vector $\boldsymbol{w}$, as in Definition \ref{genertingfunction}. Indeed,
    \begin{align*}
    &\sum_{k=0}^\infty\prod_{i=1}^n\Big([k+1]_{z_i}+w_iz_{-i}^{-1}[k]_{z_{-i}^{-1}}\Big)T^k =   \\
    =& \sum _{k=0}^\infty \Big(\prod_{i=1}^n\Big( \sum_{m_i=0}^k z_i^{m_i} + \sum_{m_i=-k}^{-1} w_i z_{-i}^{m_i}\Big)\Big)T^k = \\ 
    =& \sum_{\substack{k\geq0 \\ -k \leq m_i\leq k}} T^k \prod_{m_i\geq 0 } z_i^{m_i} \prod_{m_i<0} w_i z_{-i}^{m_i} = \\ =&\sigma_{\cone([-1,1]^n)}(\boldsymbol{w};z_{\pm 1},z_{\pm 2},\dots,z_{\pm n},T),
    \end{align*}
    where the last identity follows from $\cone([-1,1]^n)=\{(x_0,x_1,\dots,x_n): x_0\geq 0, |x_i|\leq x_0\}$. \\
    Moreover, by Lemma \ref{decomposition}, we have
    \begin{equation*}
        \sigma_{\cone([-1,1]^n)}(\boldsymbol{w};z_{\pm 1},z_{\pm 2},\dots,z_{\pm n},T) = \sum_{\pi^\varepsilon\in B_n} \sigma_{\cone(\Delta_{\pi^\varepsilon})}(\boldsymbol{w};z_{\pm 1},z_{\pm 2},\dots,z_{\pm n},T).
    \end{equation*}
    Our claim is now equivalent to proving the identity 
    \begin{equation*}
        \sigma_{\cone(\Delta_{\pi^\varepsilon})}(\boldsymbol{w};z_{\pm 1},z_{\pm 2},\dots,z_{\pm n},T) = \alpha(\pi^\varepsilon,\boldsymbol{w})\frac{\prod_{j \in \Des(\pi^\varepsilon)}z_{\varepsilon_{j+1}\pi_{j+1}}^{\varepsilon_{j+1}}z_{\varepsilon_{j+2}\pi_{j+2}}^{\varepsilon_{j+2}}\dots z_{\varepsilon_n\pi_n}^{\varepsilon_{n}}T}{\prod_{j=0}^n (1-z_{\varepsilon_{j+1}\pi_{j+1}}^{\varepsilon_{j+1}}z_{\varepsilon_{j+2}\pi_{j+2}}^{\varepsilon_{j+2}}\dots z_{\varepsilon_n\pi_n}^{\varepsilon_{n}}T)}.
    \end{equation*}
    Let $M_j = T\prod_{i=j+1}^n z_{\varepsilon_i\pi_i}^{\varepsilon_i}$ for $0\leq j\leq n$. We then have 
    \begin{align*}
        &\alpha(\pi^\varepsilon,\boldsymbol{w})\frac{\prod_{j \in \Des(\pi^\varepsilon)}z_{\varepsilon_{j+1}\pi_{j+1}}^{\varepsilon_{j+1}}z_{\varepsilon_{j+2}\pi_{j+2}}^{\varepsilon_{j+2}}\dots z_{\varepsilon_n\pi_n}^{\varepsilon_{n}}T}{\prod_{j=0}^n (1-z_{\varepsilon_{j+1}\pi_{j+1}}^{\varepsilon_{j+1}}z_{\varepsilon_{j+2}\pi_{j+2}}^{\varepsilon_{j+2}}\dots z_{\varepsilon_n\pi_n}^{\varepsilon_{n}}T)} = \\
        =& \alpha(\pi^\varepsilon,\boldsymbol{w}) \frac{\prod_{j \in \Des(\pi^\varepsilon)}M_j}{\prod_{j=0}^n (1-M_j)}= \\
        =& \alpha(\pi^\varepsilon,\boldsymbol{w}) \sum_{ \substack{m_0,\dots,m_n\geq 0\\ m_j\geq1 \text{ if }j \in \Des(\pi^\varepsilon)}}^\infty \prod_{j=0}^n M_j^{m_j} = \\
        =& \alpha(\pi^\varepsilon,\boldsymbol{w}) \sum_{ \substack{m_0,\dots,m_n\geq0\\ m_j\geq1 \text{ if }j \in \Des(\pi^\varepsilon)}}^\infty T^{m_0+\dots + m_n} \prod_{i=1}^n z_{\varepsilon_i\pi_i}^{\varepsilon_i(m_0+\dots + m_{i-1})}
    \end{align*}
    where the last equality follows from 
    \begin{equation*}
        \prod_{j=0}^n M_j^{m_j} = T^{m_0+\dots m_n} \prod_{i=1}^n z_{\varepsilon_i \pi_i}^{\varepsilon_i(m_0+\dots+m_{i-1})}.
    \end{equation*}
    Let $b_l=m_0+\dots + m_{l-1}$ with $b_0=0$ and $k=m_0+\dots+m_n$. We have $0 \leq b_1 \leq b_2 \leq \dots \leq b_n \leq k$ and $b_j<b_{j+1}$  if $j \in \Des(\pi^\varepsilon)$. Then
    \begin{align*}
        &\alpha(\pi^\varepsilon,\boldsymbol{w}) \sum_{ \substack{m_0,\dots,m_n\geq0\\ m_j\geq1 \text{ if }j \in \Des(\pi^\varepsilon)}}^\infty T^{m_0+\dots + m_n} \prod_{i=1}^n z_{\varepsilon_i\pi_i}^{\varepsilon_i(m_0+\dots + m_{i-1})} = \\ 
        =& \prod_{\substack{i \in [n] \\ \varepsilon_i=-1}}  w_{\pi_i} \sum_{\substack{k\geq 0, \, 0 \leq b_1 \leq \dots \leq b_n \leq k \\ b_j<b_{j+1} \text{ if } j \in \Des(\pi^\varepsilon) }} T^k\prod_{j=1}^{n}z_{\varepsilon_j\pi_j}^{\varepsilon_jb_j}= \\
        =&\prod_{\substack{i \in [n] \\ \varepsilon_i=-1}}  w_{\pi_i} \sum_{\substack{k \geq 0, \, 0 \leq b_1\leq \dots \leq b_n \leq k \\ b_j<b_{j+1} \text{ if } j \in \Des(\pi^\varepsilon) }} T^k\prod_{\substack{i \in [n]\\\varepsilon_i=1}}z_{\varepsilon_i\pi_i}^{\varepsilon_ib_i}\prod_{\substack{i \in [n]\\\varepsilon_i=-1}}z_{\varepsilon_i\pi_i}^{\varepsilon_ib_i}= \\
        =&\sum_{\substack{k \geq 0, \, 0 \leq b_1\leq \dots \leq b_n \leq k \\ b_j<b_{j+1} \text{ if } j \in \Des(\pi^\varepsilon) }} T^k\prod_{\substack{i \in [n]\\\varepsilon_i=1}}z_{\varepsilon_i\pi_i}^{\varepsilon_ib_i}\prod_{\substack{i \in [n]\\\varepsilon_i=-1}}w_{\pi_i}z_{\varepsilon_i\pi_i}^{\varepsilon_ib_i}= \\
        =& \sigma_{\cone(\Delta_{\pi^\varepsilon})}(\boldsymbol{w};z_{\pm 1},z_{\pm 2},\dots,z_{\pm n},T)\qedhere
    \end{align*} 
\end{proof}
\end{theorem}
For a more detailed description of the decomposition of $B_n$ in terms
of $I_n$ and the associated polyhedral construction, we refer
to \cite[\S 3]{coning} and \cite[\S6]{coning}.
\section{Hadamard products and disjoint union of hypergraphs} \label{sec4}
In this section we study the behaviour of ask zeta functions of modules of matrices under the operation of union with a full module of matrices. Using properties of the Hadamard product of formal power series, we can describe this direct sum for a generic module of matrices $M$. The main result of this section is the interpretation of this operation in terms of Eulerian polynomials and Stirling numbers of second kind. \\

The next proposition will be frequently used in the next sections.
\begin{proposition} [{\cite[Corollary 3.6]{Tob2018}}] \label{union=had}
    Let $\mathfrak{O}$ be a compact discrete valuation ring. Let $M\subseteq \M_{d,e}(\mathfrak{O})$ and $M'\subseteq \M_{d',e'}(\mathfrak{O})$ be modules of matrices. Let $M\oplus M'\subseteq \M_{d+d',e+e'}(\mathfrak{O})$ be their direct sum. Then 
    \begin{equation*}
        Z^{\ask}_{M\oplus M'}(T) = Z^{\ask} _M(T) *_T Z^{\ask}_{M'}(T).
    \end{equation*}
\end{proposition}
The following theorem describes the effect of taking direct sums with full matrix modules in terms of substitutions and differential operators.
\begin{theorem} \label{hadamard Mde}
    Let $\mathfrak{O}$ be a compact discrete valuation ring. Let $M$ be a module of matrices over $\mathfrak{O}$ and let $e,d$ be non-negative integers.
    \begin{itemize}
        \item If $d\neq e$, then
        \begin{equation*}
            Z^{\ask}_{M \oplus \M_{d,e}(\mathfrak{O})}(T) = \frac{1-q^{d}}{q^{e}-q^{d}} Z^{\ask}_M (q^{d-e}T) - \frac{1-q^{e}}{q^{e}-q^{d}}Z^{\ask}_M(T).
        \end{equation*}
        \item If $d=e$, then
        \begin{equation*}
            Z^{\ask}_{M \oplus M_{d,d}(\mathfrak{O})}(T) = Z^{\ask}_M(T) + (1-q^{-d})T\frac{\mathrm{d}
            }{\mathrm{d}T}Z^{\ask}_M(T).
        \end{equation*}
    \end{itemize}
    where $q$ denotes the residue field size of $\mathfrak{O}$.
\begin{proof}
By Proposition \ref{union=had} and \cite[Proposition 1.5]{Tob2018} (see Table \ref{tab:classical Lie algebras}), we have
\begin{equation*}
    Z^{\ask}_{M \oplus \M_{d,e}(\mathfrak{O})}(T) = Z^{\ask}_{M}(T)*_T Z^{\ask}_{\M_{d,e}(\mathfrak{O})}(T), 
\end{equation*}
and
\begin{equation*}
    Z^{\ask}_{\M_{d,e}(\mathfrak{O})}(T)= \frac{1-q^{-e}T}{(1-T)(1-q^{d-e}T)}. 
\end{equation*}
Moreover
\[
\frac{1-q^{-e}T}{(1-T)(1-q^{d-e}T)}
=
\begin{cases}
\displaystyle
\frac{1-q^d}{q^e-q^d}\frac{1}{1-q^{d-e}T}- \frac{1-q^e}{q^e-q^d}\frac{1}{1-T},
& \text{if } d\neq e, \\[10pt]
\displaystyle
\frac{q^{-d}}{1-T}
+
\frac{1-q^{-d}}{(1-T)^2},
& \text{if } d=e.
\end{cases}
\]
The result follows by linearity of the Hadamard product
and by observing that, for any formal power series $f(T)$, we have
\begin{align*}
    &f(T)*_T\frac{1}{1-aT}=f(aT) \quad  \text{and}
&f(T)*_T\frac{1}{(1-T)^2}
=f(T)+T\frac{\mathrm{d}}{\mathrm{d}T}f(T).
\end{align*}
\end{proof}
\end{theorem}

\subsection{Block hypergraphs}
Let $H_1= (V_1,E_1,|\cdot|_1)$ and $H_2= (V_2,E_2,|\cdot|_2)$ be two hypergraphs with disjoint vertex sets. The \textbf{disjoint union} $H_1 \oplus H_2$ is the hypergraph on the vertex set $V_1 \sqcup V_2$ with hyperedge set $E_1 \sqcup E_2$ and support function $||e_i|| = |e_i|_i$ for $e_i \in E_i$. 

Proposition \ref{union=had} translates into the following result.
\begin{proposition} [{\cite[Proposition 5.12]{Cico}}]
Let $H_1$ and $H_2$ be two hypergraphs with disjoint vertex sets. Then
    \begin{equation*}
    W_{H_1 \oplus H_2}(X,T) = W_{H_1}(X,T) *_T W_{H_2}(X,T).
\end{equation*}
\end{proposition}
Theorem \ref{thmC} gives an explicit formula for $W_{H_1 \oplus H_2}(X,T)$ in terms of $\widehat{\mathrm{WO}}(V_1 \sqcup V_2)$. However, as described in \cite[\S 5.2]{Cico}, this approach does not take advantage of the fact that $H_1 \oplus H_2$ is a disjoint union. 

The $n \times m$ \textbf{block hypergraph} $\BH _{n,m}$ is the hypergraph whose incidence matrix is the $n\times m$ matrix with all entries equal to $1$. In particular, the module $\M(\BH_{n,m})$ is the module $\M_{n,m}(\Z)$ of all $n \times m$ matrices over $\Z$. We will denote $\bigoplus_{i=1}^k \BH _{n_i,m_i}$ by $\boldsymbol{\BH_{n,m}}$ for $n_i$ and $m_i$ non-negative integers. We can now formally state \cite[Question 10.4(a)]{Cico} and \cite[Question 10.4(b)]{Cico}.
\begin{question}[{\cite[Question 10.4(a)]{Cico}}] \label{Q10a}
    Let $\boldsymbol{n} \in \Z_{\geq 0}^k$. Is there an interpretation of the rational functions $W_{\boldsymbol{\BH_{n,n}}}$ in terms of statistics on Weyl groups (or more general reflection) groups?
\end{question}
\begin{question}[{\cite[Question 10.4(b)]{Cico}}] \label{Q10b}
        Let $\boldsymbol{n},\boldsymbol{m} \in \Z_{\geq 0}^k$. Is there an interpretation of the rational functions $W_{\boldsymbol{\BH_{n,m}}}$ in terms of statistics on Weyl groups (or more general reflection) groups?
\end{question}

Theorem \ref{hadamard Mde} has the following consequence for hypergraphs. 
\begin{theorem} \label{hadamard with block}
    Let $H$ be a hypergraph and let $m,n$ be positive integers. 
    \begin{itemize}
        \item If $n\neq m$, we have 
        \begin{equation*}
            W_{H \oplus \BH_{n,m}}(X,T) = \frac{1-X^{n}}{X^{m}-X^{n}} W_H(X,X^{n-m}T) - \frac{1-X^{m}}{X^{m}-X^{n}}W_H(X,T).
        \end{equation*}
        \item If $n=m$, we have 
        \begin{equation*}
            W_{H \oplus \BH_{n, n}}(X,T) = W_H(X,T) + (1-X^{-n})T\frac{\mathrm{d}}{\mathrm{d}T}W_H(X,T).
        \end{equation*}
    \end{itemize}
\end{theorem}

\begin{remark} \label{operators}
  Theorem \ref{hadamard with block} leads us to define the operators
\begin{align*}
    \mathcal{L}_{n,m}[f](T) &= \frac{1-X^{n}}{X^{m}-X^{n}} f(X,X^{n-m }T) - \frac{1-X^{m}}{X^{m}-X^{n}}f(X,T) \\
    \mathcal{T}_{n}[f](T) &=  f(X,T) + (1-X^{-n})T\frac{\mathrm{d}}{\mathrm{d}T}f(X,T)
\end{align*}
on $\Q(X,T)$.\\  

For a sequence $(\boldsymbol{n},\boldsymbol{m})=(n_i,m_i)_{i \in [k]} \in  \Z_{\geq0}^{2k}$ such that $n_i\neq m_i$ for any $i \in [k]$, we define $\mathcal{L}_{[k]} := \mathcal{L}_{1}\circ \mathcal{L}_2\circ \dots \circ \mathcal{L}_{k}$ where $\mathcal{L}_i:=\mathcal{L}_{n_i,m_i}$. For a rational function $f \in \Q(X,T)$, it is clear by induction that 
\begin{equation} \label{operatorL}
    \mathcal{L}_{[k]}[f](T) = \sum _{S \subseteq [k]} C(S) f(X,X^{\Delta(S)}T)
\end{equation}

with $C(S)=(-1)^{k-|S|}\prod_{i \in S} \frac{1-X^{n_i}}{X^{m_i}-X^{n_i}} \prod_{i \notin S} \frac{1-X^{m_i}}{X^{m_i}-X^{n_i}} $ and $\Delta(S)=\sum_{i \in S}(n_i - m_i)$. \\ 
In the same way, for a sequence $\boldsymbol{n} = (n_i)_{i \in [k]} \in \Z_{\geq 0}^k$, we define 
$\mathcal{T}_{[k]} := \mathcal{T}_{1}\circ \mathcal{T}_2\circ \dots \circ \mathcal{T}_{k}$ where $\mathcal{T}_i:=\mathcal{T}_{n_i}$. For a rational function $f \in \Q(X,T)$, it is clear by induction that 
\begin{equation} \label{operatorT}
    \mathcal{T}_{[k]}[f](T) = \sum_{j=0}^k \Big[\sum _{\substack{S \subseteq [k] \\ |S|=j}} \prod_{i \in S} (1-X^{-n_i}) \Big] \Big(T \frac{\mathrm{d}}{\mathrm{d}T}\Big)^j f(X,T).
\end{equation}
\end{remark}

\begin{proposition} \label{non-square block}
   Let $(\boldsymbol{n},\boldsymbol{m})=(n_i,m_i)_{i \in [k]} \in  \Z_{\geq0}^{2k}$ such that $n_i\neq m_i$ for any $i \in [k]$. Then 
   \begin{equation*}
          W_{\boldsymbol{\BH_{n,m}}}(X,T) = 
   \sum _{S \subseteq [k]} C(S) \frac{1}{1-X^{\Delta(S)}T}
   \end{equation*}
   where $\boldsymbol{\BH_{n,m}}=\bigoplus_{i \in [k]} \BH_{n_i,m_i}$
   
   \begin{proof}
       Let $H_{\varnothing}$ be the hypergraph without vertices and hyperedges, then 
       \begin{equation*}
           \boldsymbol{\BH_{n,m}}= H_{\varnothing} \oplus\boldsymbol{\BH_{n,m}}.
       \end{equation*}
 In particular, we have
       \begin{align*}
       W_{\boldsymbol{\BH_{n,m}}}(X,T) = 
       W_{H_{\varnothing} \oplus\boldsymbol{\BH_{n,m}}}(X,T) = \\
       =\mathcal{L}_{[k]}[W_{H_{\varnothing}}](T) =
       \sum _{S \subseteq [k]} C(S) W_{H_{\varnothing}}(X,X^{\Delta(S)}T),
       \end{align*}
       where the last equality follows from Equation \ref{operatorL} in Remark \ref{operators}.
       The result follows from $W_{H_{\varnothing}}(X,T)=\frac{1}{1-T}.$
   \end{proof}
\end{proposition}

\begin{proposition} 
   Let $\boldsymbol{n}=(n_i)_{i \in [k]}$ be a sequence of non-negative integers. Then 
   \[ 
   W_{\boldsymbol{\BH_{n,n}}}(X,T) = 
    \sum_{j=0}^k \Big[\sum _{\substack{S \subseteq [k] \\ |S|=j}} \prod_{r \in S} (1-X^{-n_r}) \Big] \sum_{i=0}^j s(j,i) \frac{i!T^i}{(1-T)^{i+1}}.
   \]
   where $s(j,i)$ denotes the Stirling numbers of second kind \cite[Sequence A008277]{OEIS}.
   \begin{proof}
       The statement follows from Equation \ref{operatorT} in Remark \ref{operators}, the fact that $\Big(T \frac{\mathrm{d}}{\mathrm{d}T}\Big)^j f = \sum_{i=0}^j s(j,i)T^i \frac{\mathrm{d}^i}{\mathrm{d}T^i}f$ \cite[\S1, Exercise 47]{Stanley} and $W_{H_{\varnothing}}(X,T)=\frac{1}{1-T}$ for the hypergraph $H_\varnothing$ without vertices and hyperedges.
   \end{proof}
\end{proposition}
Given the Eulerian polynomial $A_n(T)=\sum_{\tau \in S_n}T^{\des(\tau)}$ and the identity $A_n(T)=\sum_{k=1}^n k! s(n,k)(T-1)^{n-k}$ \cite[\S1, Exercise 133]{Stanley}, we can rewrite the previous proposition as follows.
\begin{corollary}
Let $\boldsymbol{n}=(n_i)_{i \in [k]}$ be a sequence of non-negative integers. Then 
    \begin{equation*}
        W_{\boldsymbol{\BH_{n,n}}}(X,T) = 
    \sum_{j=0}^k \Big[\sum _{\substack{S \subseteq [k] \\ |S|=j}} \prod_{r \in S} (1-X^{-n_r}) \Big] \frac{T^jA_j(T^{-1})}{(1-T)^{j+1}}.
    \end{equation*}
\end{corollary}

\section{Poles and Hadamard products}\label{section poles and had} \label{sec5}
In this section we study the maximal pole of the rational function associated to a hypergraph using Theorem \ref{thmC}. We investigate the consequences of Theorem \ref{hadamard} for the disjoint union of hypergraphs with a focus on Question \ref{Q10a} and Question \ref{Q10b}.\\

Let $\theta: M \to \M_{d,e}(\mathfrak{O})$ be an $\mathfrak{O}$-module representation of a finitely generated $\mathfrak{O}$-module $M$. 
We denote as $\mathcal{P}_{\mathfrak{O}}(M)$ the set of real poles of $Z_\theta^{\ask}(q^{-s})$ and $\mathcal{MP}_\mathfrak{O}(M)$ the number of its real poles counted with multiplicity. In the case of a hypergraph $H$ with incidence representation $\eta$, we will use $\mathcal{P}_q(H)$ and $\mathcal{MP}_q(H)$ instead of $\mathcal{P}_\mathfrak{O}(\eta^\mathfrak{O})$ and $\mathcal{MP}_\mathfrak{O}(\eta^\mathfrak{O})$ where $q$ denotes the residue field size of $\mathfrak{O}$. 

Recall that $\widehat{\mathrm{WO}}(V)$ denotes the set of flags of subsets of $V$. Note that we allow both the empty set and the set $V$ to be part of the flags. For a hypergraph $H$, let $\varphi := \varphi(H)$ be the maximal real pole of $W_H(q,q^{-s})$, i.e. $\varphi = \max \mathcal{P}_q(H)$. In the following we will denote $\varphi(U)=|U|-|\check{U}|$. A flag $y\in \widehat{\mathrm{WO}}(V)$ is said to be an $\boldsymbol{(\alpha,r)}$-\textbf{flag} if $\alpha$ appears in the multiset $\{\{\varphi(U): U \in y\}\}$ with multiplicity $r$.
\begin{remark}
Let $H_1$ and $H_2$ be hypergraphs. By a classical result of Hadamard \cite[Section 1]{Had}, we can determine the candidate poles of $W_{H_1 \oplus H_2}(q,T)$ in terms of poles of $W_{H_1}(q,T)$ and $W_{H_2}(q,T)$. Indeed $\mathcal{P}_q(H_1\oplus H_2) \subseteq \mathcal{P}_q(H_1)+\mathcal{P}_q(H_2)$, where the sum of sets is the \textbf{Minkowski sum}  $A+B=\{a+b: a \in A, b \in B\}$. Note that equality does not hold in general.
\end{remark}
The following theorem gives an explicit description of the maximal real pole of $W_H(q,q^{-s})$ and its order.
In particular, we show that they do not depend on the size $q$ of the residue field of $\mathfrak{O}$.
\begin{theorem} \label{maximal pole}
Let $H$ be a hypergraph. Then $\varphi= \max_{U \subseteq V} (|U| - |\check{U}|)$. Moreover, the order of this pole is the maximum integer $k$ such that there exists a $(\varphi,k)$-flag.
\begin{proof}
Let $\beta = \max_{U \subseteq V} (|U| - |\check{U}|)$ and let $k$ be the maximum integer such that $\widehat{\mathrm{WO}}(V)$ contains a $(\beta,k)$-flag. By maximality of $k$, the rational function $(1-q^\beta T)^k W_H(q,T)$ is regular at $T=q^{-\beta}$. It remains to prove that
\begin{equation}
        (1-q^\beta T)^k W_H(q,T)_{|T=q^{-\beta}} \neq 0.
\end{equation}
We can use Equation \eqref{weak order equation} and restrict only to the set $\mathcal{F}$ of $(\beta,k)$-flags. We then have
\begin{align*}
        (1-q^{\beta}T)^kW _{H} (q, T) = &
\sum_{y \in \widehat{\mathrm{WO}}(V)}
(1 - q^{-1})^{|\sup(y)|} (1-q^{\beta}T)^k
\prod_{U \in y}
\frac{q^{|U| - |\check{U}|}T
}{
1 - q^{|U| - |\check{U}|}T
} = \\
=& \sum_{y \in \mathcal{F}}
(1 - q^{-1})^{|\sup(y)|} (1-q^{\beta}T)^k
\prod_{U \in y}
\frac{q^{|U| - |\check{U}|}T
}{
1 - q^{|U| - |\check{U}|}T
} = \\
=&\sum_{y \in \mathcal{F}}(1-q^{-1})^{|\sup(y)|}(q^\beta T)^k \prod_{_{\substack{U \in y \\ \varphi(U)\neq \beta}}}\frac{q^{\beta(U)}T}{1-q^{\beta(U)}T}.   
\end{align*}
In particular, with $T=q^{-\beta}$, we obtain
\begin{equation*}
        \sum_{y \in \mathcal{F}}\Big(1-\frac{1}{q}\Big)^{|\sup(y)|} \prod_{_{\substack{U \in y \\ \varphi(U)\neq \beta}}} \frac{1}{q^{\beta -\beta(U)}-1}.
\end{equation*}
    The result follows from $\frac{1}{q^{\beta -\varphi(U)}-1}$ being positive for any $U$ in the product.
\end{proof}
\end{theorem}
\begin{corollary} \label{additivity of max pole}
    Let $H_1= (V_1,E_1,|\cdot|_1)$ and $H_2= (V_2,E_2,|\cdot|_2)$ be two hypergraphs. Then 
    \begin{equation*}
        \varphi(H_1 \oplus H_2) = \varphi(H_1) + \varphi(H_2).
    \end{equation*}
    \begin{proof}
        The statement follows from Theorem \ref{maximal pole} and $\max_{U \subseteq V} (|U| - |\check{U}|) = \max_{U \subseteq V_1} (|U| - |\check{U}|) + \max_{U \subseteq V_2} (|U| - |\check{U}|)$.
    \end{proof}
\end{corollary}
\subsection{Ask zeta functions with 2 poles}
Let $M$ be a module of matrices over $\mathfrak{O}$ and suppose that $\mathcal{MP}_\mathfrak{O}(M)=2$. In particular, by \cite{Tob2018}, this class of modules contains the Lie algebras $\mathfrak{gl}_d$, $\mathfrak{sl}_d$, $\mathfrak{so}_d$, and $\mathfrak{sp}_{2d}$ over a compact discrete valuation ring $\mathfrak{O}$, with the additional assumption that $\mathfrak{O}$ has characteristic different from $2$ in the case of $\mathfrak{so}_d$. 
\begin{table}[htbp]
    \centering
    \renewcommand{\arraystretch}{1.8}
    \begin{tabular}{r|c|c}
        $\mathfrak{g}$ & 
        $Z_{\mathfrak{g}(\mathfrak{O})}^{\ask}(T)$ &
        Reference \\
        \hline
        $\mathfrak{gl}_d$ &
        $\displaystyle\frac{1-q^{-d}T}{(1-T)^2}$ &
        \cite[Proposition 1.5]{Tob2018} \\

        $\mathfrak{sl}_d$ &
        $\displaystyle\frac{1-q^{-d}T}{(1-T)^2}$ &
        \cite[Corollary 5.10]{Tob2018} \\

        $\mathfrak{so}_d$ &
        $\displaystyle\frac{1-q^{1-d}T}{(1-T)(1-qT)}$ &
        \cite[Proposition 5.11]{Tob2018} \\

        $\mathfrak{sp}_{2d}$ &
        $\displaystyle\frac{1-q^{-2d}T}{(1-T)^2}$ &
        \cite[Proposition 5.14]{Tob2018}
    \end{tabular}
    \caption{Ask zeta functions of classical Lie algebras.}
    \label{tab:classical Lie algebras}
\end{table}

In the case of a hypergraph $H$, using the functional equation from Theorem \ref{Functional equation} and \cite[Theorem 4.10]{Tob2018} we can prove the next proposition. 
\begin{proposition}
Let $\mathfrak{O}$ be a compact discrete valuation ring and let $q$ be the size of its residue field. Let $H$ be a hypergraph and suppose that $\mathcal{MP}_q(H)=2$. Then
    \begin{equation}\label{two poles equation}
    Z^{\ask}_{\eta^\mathfrak{O}}(T)=W_{H}(q,T) = \frac{1-q^{c}T}{(1-q^{a}T)(1-q^{b}T)}
\end{equation} 
with $a \neq c \neq b$.
\end{proposition}
 Note that, for an arbitrary module of matrices $M$,
the condition $\mathcal{MP}_{\mathfrak{O}}(M)=2$
alone does not guarantee that $Z_M^{\ask}(T)$
is of the form (\ref{two poles equation}).\\ 
Let $n$ be a positive integer and let $M_1,...,M_n$ be modules of matrices over $\mathfrak{O}$ with ask zeta functions as in Equation (\ref{two poles equation}), say
\[
    Z_{M_i}^{\mathrm{ask}}(T)
    = \frac{1-q^{c_i}T}{(1-q^{a_i}T)(1-q^{b_i}T)},
\] 
where $a_i,b_i,c_i\in\mathbb Z$ for each $i\in[n]$.
Let $\delta_i = b_i - a_i$, $\lambda_i = c_i - a_i$ and $\eta_i=c_i-b_i$,  then 
\begin{equation*}
    \frac{1-q^{c_i}T}{(1-q^{a_i}T)(1-q^{b_i}T)} = \sum_{k=0}^\infty ([k+1]_{q^{\delta_i}}-q^{\eta_i}q^{\delta_i}[k]_{q^{\delta_i}})q^{a_ik}T^k.
\end{equation*}
The next theorem gives a combinatorial description of the Hadamard product
\begin{equation*}
    Z^{\ask}_{M_1}(T) *_T Z^{\ask}_{M_2}(T) *_T \cdots *_T Z^{\ask}_{M_n}(T),
\end{equation*}
using the next lemma.
\begin{lemma}[{\cite[Lemma 5.9]{Colour}}]\label{change of variabale and hadamard}
    Let $R$ be a commutative ring. Let $A(T)=\sum_{k=0}^\infty a_kT^k$ and $B(T)=\sum_{k=0}^\infty b_kT^k$ be  formal power series over $R$. Let $u,v\in R$. Then $A(uT)*_T B(vT)=(A*_T B)(uvT).$
\end{lemma}
\begin{theorem} \label{hadamard of generic matrices}
Let $n$ be a positive integer and let $M_1,...,M_n$ be modules of matrices over $\mathfrak{O}$ with ask zeta function as in Equation (\ref{two poles equation}). Let $a_i$, $\delta_i$ and $\eta_i$ be as above. For a signed permutation $\pi^\varepsilon \in B_n$ consider $\alpha_q(\pi^\varepsilon)=\prod_{\substack{i \in [n] \\ \varepsilon_{i}=-1}}-q^{\eta_{\pi_i}}$.  
Then 
      \begin{equation*}
        Z^{\ask}_{M_1}(T) *_T Z^{\ask}_{M_2}(T) *_T \cdots *_T Z^{\ask}_{M_n}(T) = \sum_{\pi^\varepsilon \in B_n} \alpha_q(\pi^\varepsilon)\frac{\prod_{j \in\Des(\pi^\varepsilon)}q^{\delta_{\pi_{j+1}}+\dots + \delta_{\pi_{n}}}q^{\sum_{i=1}^na_i}T}{\prod_{j=0}^n(1-q^{\delta_{\pi_{j+1}}+\dots + \delta_{\pi_{n}}}q^{\sum_{i=1}^na_i}T)}.
    \end{equation*}
    \begin{proof}
        Apply Theorem \ref{hadamard} with $z_j=z_{-j}^{-1}=q^{\delta_j},T=q^{\sum_{i=1}^na_i}T,w_j=-q^{\eta_j}$ and Lemma \ref{change of variabale and hadamard}.
    \end{proof}
\end{theorem}
\begin{corollary}\label{hadamard of hypergraphs}
    Let $n$ be a positive integer and $H_i=(V_i,E_i,|\cdot|_i)$ be a hypergraph for $1 \leq i \leq n$ such that $\mathcal{MP}_q(H_i)=2$. Let $a_i$, $\delta_i$ and $\eta_i$ be as above. For a signed permutation $\pi^\varepsilon \in B_n$ let $\alpha_q(\pi^\varepsilon)=\prod_{\substack{i \in [n] \\ \varepsilon_{i}=-1}}-q^{\eta_{\pi_i}}$.
    Then 
    \begin{equation*}
        W_{H_1 \oplus \dots \oplus H_n}(q,T) = \sum_{\pi^\varepsilon \in B_n} \alpha_q(\pi^\varepsilon)\frac{\prod_{j \in\Des(\pi^\varepsilon)}q^{\delta_{\pi_{j+1}}+\dots + \delta_{\pi_{n}}}q^{\sum_{i=1}^na_i}T}{\prod_{j=0}^n(1-q^{\delta_{\pi_{j+1}}+\dots + \delta_{\pi_{n}}}q^{\sum_{i=1}^na_i}T)}.
    \end{equation*}
\end{corollary}
\begin{remark} \label{other colouring}
Theorem \ref{hadamard of generic matrices} answers Question \ref{Q10a} and Question \ref{Q10b}. An answer to Question \ref{Q10a} and a partial answer to Question \ref{Q10b} have been previously given in \cite[Corollary 5.11]{Colour} in the case $\delta_1=\dots=\delta_n=:\delta$ using coloured permutations. \\
Following the
notation of \cite{Colour}, let
\[
\Pi(S_n):=
\{\pi_1^{\varkappa_1}\dots\pi_n^{\varkappa_n}:
\pi\in S_n,\ \varkappa_i\in\{0,\pi_i\}
\text{ for } i=1,\dots,n\}.
\]
If we consider the order defined in \cite[Section 2.1]{Colour}
and restrict it to $\Pi(S_n)$, we obtain
\[
n^n<(n-1)^{n-1}<\dots<1^1<1^0<\dots<(n-1)^0<n^0.
\]
Under the identification
$i^i\longleftrightarrow -i$ and
$i^0\longleftrightarrow i$, this order coincides with
the natural order on signed permutations.

In particular, there is a bijection between $\Pi(S_n)$ and
$B_n$ that preserves descent sets. So,
Theorem~\ref{hadamard of generic matrices} extends
the combinatorial description provided in
\cite[Corollary 5.11]{Colour} to the case of arbitrary
$\delta_1,\dots,\delta_n$.
\end{remark}

\begin{remark}
 Without loss of generality, we can suppose $a_i \geq b_i$. Corollary \ref{additivity of max pole} implies that the maximal candidate pole $\sum_{i=1}^n a_i$ is actually the maximal pole of  $W_{H_1 \oplus \dots \oplus H_n}(q,q^{-s})$.
\end{remark}
We speculate that the class of hypergraphs satisfying $\mathcal{MP}_q(H)=2$ admits a simple combinatorial characterisation. To formulate our conjecture we recall the following terminology from \cite[\S1]{Cico}. A hypergraph $H$ is said to be a \textbf{staircase hypergraph} if there is an order on its hyperedges
$e_1,\ldots,e_m$ such that
\[
|e_1| \subseteq |e_2| \subseteq \cdots \subseteq |e_m|.
\]

\begin{conjecture}\label{conj}
    Let $H$ be a hypergraph. If $\mathcal{MP}_q(H)=2$ for some compact discrete valuation ring $\mathfrak{O}$ with residue field of size $q$, then $H$ is a staircase hypergraph.
\end{conjecture}

Computational evidence obtained using SageMath \cite{SageMath} and the package Zeta \cite{Zeta} supports Conjecture \ref{conj} for all hypergraphs with $n$ vertices and $m$ hyperedges such that $nm\leq 32$.
\begin{remark} \label{staircase conj}
Let $H$ be a staircase hypergraph. By \cite[Proposition 5.10]{Cico}, $W_H(X,T)$
is a product of factors of the form $(1-X^AT^B)^{\pm1}$.
In \cite[Question 10.5]{Cico}, the authors ask whether the converse holds. 
Conjecture \ref{conj} is consistent with \cite[Question 10.5]{Cico}, indeed an affirmative answer to \cite[Question 10.5]{Cico} would also imply Conjecture \ref{conj}.
\end{remark}
\section{Operations on hypergraphs}\label{sec6}
In this section we investigate some consequences of the results of the previous sections with a focus of the behaviour on the ask zeta functions of hypergraphs under modifications such as adding or removing vertices. \\ 

\begin{proposition} \label{add a vertex}
Let $H$ be a hypergraph with $n$ vertices and $m$ hyperedges. Let $e$ be a hyperedge containing $\alpha$ vertices such that any vertex of $e$ is on any other hyperedge of $H$. Let $\widetilde{H}$ be the hypergraph obtained from $H$
by adding a new vertex to $e$ and to no other hyperedge. Then 
$$W _{\widetilde{H}} (X, T) = W _{H-e} (X, T)  + (1-X^{-1})\frac{1-X^{n-m}T}{1-X^{n-m+\alpha}T}T\frac{\mathrm{d}}{\mathrm{d}T}W _{H/e} (X, T)$$
where $H-e$ is the hypergraph obtained by deleting the hyperedge $e$ but keeping the vertices in it and $H/e$ is the hypergraph obtained by deleting the hyperedge $e$ and any vertex on it.
\begin{proof}
    Apply Theorem \ref{hadamard with block} and \cite[Proposition 5.24]{Cico}. 
\end{proof}
\end{proposition}

A special case where this proposition is particularly useful is the family of staircase hypergraphs.
Let $H$ be a staircase hypergraph with $n$ vertices and $m$
hyperedges, and let $\boldsymbol{m}=(m_0,\dots,m_n)$, where
$m_r$ denotes the number of hyperedges of cardinality $r$. By \cite[Proposition 3.4]{Cico}, the ask zeta function of such hypergraph can be computed through the integral
\begin{equation*}
    \int_{\mathfrak{O}V\times \mathfrak{O}} |y|^{s-n+m-1}\prod_{r=0}^{n} ||x_1,\dots,x_r,y||^{-m_r} \mathrm{d}\mu (x,y),
\end{equation*}
where $||\cdot||$ is the maximum of the norm $|\cdot|$ \footnote{This notation should not be confused with the
support function of a hypergraph introduced in
Section \ref{sec2}.} over the compact discrete valuation ring $\mathfrak{O}$ and $\mu$ is the Haar measure on $\mathfrak{O}$ such that $\mu(\mathfrak{O})=1$.
\begin{proposition} \label{integral for add vertex}
    Let $a_0,\dots,a_r$ be complex numbers. Let $F_{r,k}(a_0,\dots,a_r)$ be defined as
    \[
    \int_{\mathfrak{O}^{r}\times \mathfrak{O}\times\mathfrak{O}}|y|^{a_0}||x_1,y||^{a_1}\dots ||x_1,\dots,x_k,y,z||^{a_k}\cdots ||x_1,\cdots,x_r,y||^{a_r}\mathrm{d}\mu(x,y,z)
    \]
    If $F_{r,k}(a_0,\dots,a_r)$ is absolutely convergent, then for any $2 \leq k \leq r$
    \[
    F_{r,k}(a_0,\dots,a_r) =\frac{1-q^{-a_0-2}}{1-q^{-a_0-1}} F_{r-1,k-1}(a_0+a_1+1,a_2,\dots,a_r).
    \]
    \begin{proof}
        We divide the domain of integration into the regions defined by $|x_1|\leq |y|$ and $|x_1|>|y|$. We then have two change of variables. In the region $|x_1|\leq |y|$, we have $x_1 = uy$ with $u \in \mathfrak{O}$. In the region $|x_1|>|y|$, we have $y = ux_1$ with $u \in \mathfrak{P}$.
        We then obtain 
        \begin{equation*}
            F_{r,k}(a_0,...,a_r) = \Big(1+ \int_\mathfrak{P}|u|^{a_0}\mathrm{d}\mu(u)\Big)F_{r-1,k-1}(a_0+a_1+1,a_2,\dots,a_r).
        \end{equation*}
        The result follow from $\Big(1+ \int_\mathfrak{P}|u|^{a_0}\mathrm{d}\mu(u)\Big)=\frac{1-q^{-a_0-2}}{1-q^{-a_0-1}}.$

    \end{proof}
\end{proposition}
Combining Proposition \ref{integral for add vertex} and Theorem \ref{hadamard with block}, we can explicitly compute the ask zeta function of a hypergraph obtained from a staircase hypergraph by adding a new vertex to exactly one hyperedge. The following example illustrates how the factorisation property discussed in Remark \ref{staircase conj} may be lost under this operation.

Let $\Tr_r$ be the staircase hypergraph associated to $\boldsymbol{m}=(0,1,\dots,1)\in \N^{r+1}$. In terms of incidence matrices, $\Tr_r$ is the hypergraph with $r\times r$ incidence matrix 
\[
\begin{pmatrix}
1 & 1 & 1 & \cdots & 1 \\
0 & 1 & 1 & \cdots & 1 \\
0 & 0 & 1 & \cdots & 1 \\
\vdots & \vdots & \vdots & \ddots & \vdots \\
0 & 0 & 0 & \cdots & 1
\end{pmatrix}
\]
In particular, this matrix gives a canonical order to vertices and hyperedges of $\Tr_r$.
\begin{proposition}
    Let $\Tr_{r,k}$ be the hypergraph obtained by adding a new vertex to the $k$-th hyperedge and to no other hyperedge. Then 
\[W _{\Tr_{r,k}} (X, T) = \frac{f_{r-k}(X,T)(1-X^{-1}T)^{r-k-1}}{(1-XT)^k(1-T)^{r-2(k-1)}}\]
where 
\[f_n(X,T)=(1-X^{-1}T)^2+nT(1-X^{-1})^2.\]
\begin{proof}
    Apply Proposition \ref{integral for add vertex} to suppose the new vertex to be in the first hyperedge and apply Proposition \ref{add a vertex}.
\end{proof}
\end{proposition}

\subsection*{Acknowledgements}
The author is grateful to Angela Carnevale and Tobias Rossmann for helpful discussions and valuable
comments on earlier versions of this article. 

The author was supported by Taighde Éireann -- Research Ireland via grant number 22/FFP-P/11449.

\subsection*{AI Declaration}
The author used ChatGPT for literature search, proofreading, and editorial assistance.

\bigskip

\noindent
Mario Falciatore\\
E-mail: \href{mailto:YOUR_EMAIL}{m.falciatore1@universityofgalway.ie}

\medskip

\noindent
School of Mathematical and Statistical Sciences\\
University of Galway\\
Galway\\
Ireland

\end{document}